\documentclass[12pt,a4paper,reqno]{article}
\usepackage[T1]{fontenc}
\usepackage{lmodern}
\usepackage[a4paper,left=25mm,top=28.4mm,textwidth=160mm,textheight=225mm,
headheight=0pt,headsep=0pt,footskip=12mm]{geometry}
\usepackage{amsmath,amssymb,amsthm,mathtools}
\usepackage{microtype,needspace,indentfirst,xcolor}
\usepackage[colorlinks=true,linkcolor=red,anchorcolor=green,
citecolor=blue,urlcolor=blue,bookmarksopen=true,
bookmarksnumbered=true,bookmarksdepth=2]{hyperref}
\hypersetup{
  pdftitle={Sharp thresholds for global and exterior stability of the Henon--Lane--Emden system with independent weights},
  pdfauthor={Kui Li, Haoyang Lu, Zhitao Zhang},
  pdfsubject={Global stability and stability outside a compact set for the weighted elliptic system}}
\numberwithin{equation}{section}
\theoremstyle{plain}
\newtheorem{theorem}{Theorem}[section]
\newtheorem{lemma}[theorem]{Lemma}
\newtheorem{proposition}[theorem]{Proposition}
\newtheorem{remark}[theorem]{Remark}
\theoremstyle{definition}
\newtheorem{definition}[theorem]{Definition}
\theoremstyle{plain}
\newcommand{\R}{\mathbb R}
\newcommand{\Sph}{\mathbb S^{N-1}}
\newcommand{\Cyl}{\mathcal C}
\newcommand{\dd}{\,\mathrm d}
\newcommand{\gradw}{\nabla_\omega}
\newcommand{\proofpart}[1]{%
  \par\medskip\Needspace{3\baselineskip}%
  \noindent\textbf{#1.}\enspace\ignorespaces}
\allowdisplaybreaks[2]
\title{\large\textbf{Classification for stable solutions of the H\'enon--Lane--Emden system}}
\author{Kui Li$^{a}$,~~Haoyang Lu$^{b,c}$~and~Zhitao Zhang$^{b,c}$\\
{\small $^{a}$ School of Mathematics and Statistics, Zhengzhou University, Zhengzhou 450001, P.~R.~China}\\
{\small $^{b}$ State Key Laboratory of Mathematical Sciences, Academy of Mathematics and Systems}\\
{\small Science, Chinese Academy of Sciences, Beijing 100190, P.~R.~China}\\
{\small $^{c}$ School of Mathematical Sciences, University of Chinese Academy of Sciences,}\\
{\small Beijing 100049, P.~R.~China}\\
{\small E-mails: \href{mailto:likui@zzu.edu.cn}{likui@zzu.edu.cn} (K.~Li),
\href{mailto:luhaoyang25@mails.ucas.ac.cn}{luhaoyang25@mails.ucas.ac.cn} (H.~Lu),}\\
{\small \href{mailto:zzt@math.ac.cn}{zzt@math.ac.cn} (Z.~Zhang)}}
\date{}

\begin{document}
\begingroup
\setlength{\tabcolsep}{0pt}
\hypersetup{urlcolor=black}
\maketitle
\endgroup
\begin{abstract}
We study the positive solutions of the H\'enon--Lane--Emden system
\begin{equation*}
      \left\{
       \begin{aligned}
         &-\Delta u=|x|^a v^p,\qquad x\in \R^N,\\
         &-\Delta v=|x|^b u^q, \qquad x\in \R^N.
       \end{aligned}
     \right.
\end{equation*}
If $N\ge3$, $p,q>0$, $pq>1$ and $a,b>-2$, then we show that it admits globally stable positive classical solutions if and only if $\alpha+\beta<N-2$ and $(p,q)$ lies on or above the Joseph--Lundgren curve, i.e. $(p,q)$ satisfies
\[
pq\,\alpha\beta(N-2-\alpha)(N-2-\beta)
\le\left(\frac{(N-2)^2-(\alpha-\beta)^2}{4}\right)^2,
\]
where $\alpha=\frac{a+2+p(b+2)}{pq-1}$ and $\beta=\frac{b+2+q(a+2)}{pq-1}$.
For positive classical solutions which are stable outside a compact set, we also give optimal classification and prove that such solutions exist only if $\alpha+\beta=N-2$, or $\alpha+\beta<N-2$ and $(p,q)$ lies on or above the Joseph--Lundgren curve. In both existence results, the solutions can be chosen to be radially symmetric.
\\[0.3em]
\textbf{Keywords:} H\'enon--Lane--Emden system, positive classical solution,
stable solutions, Joseph--Lundgren curve.\\[0.3em]
\textbf{AMS Subject Classification (2020):} 35J47, 35B35, 35B33.
\end{abstract}

\section{Introduction}\label{sec:intro}
Consider the H\'enon--Lane--Emden system
\begin{equation}\label{eq:w-system}
\begin{cases}
-\Delta u=|x|^av^p,\quad x\in\R^N,\\
-\Delta v=|x|^bu^q,\quad x\in\R^N,
\end{cases}
\end{equation}
where $N\ge3$, $p,q>0$, $pq>1$ and $a,b\in\R$.
Since $a$ or $b$ may be negative, for a positive classical solution $(u,v)$ of the system \eqref{eq:w-system} we mean that
\[
 u,v\in C(\R^N)\cap C^2(\R^N\setminus\{0\})
\]
and
\[
u>0,~~v>0~~~~\mbox{in}~~\R^N\setminus\{0\}.
\]

For $pq>1$, let 
\begin{equation}\label{eq:w-exponents}
\alpha=\frac{a+2+p(b+2)}{pq-1}~~\mbox{and}~~\beta=\frac{b+2+q(a+2)}{pq-1}.
\end{equation}
Then
\[
 \frac{N+a}{p+1}+\frac{N+b}{q+1}=N-2
 \quad\Longleftrightarrow\quad \alpha+\beta=N-2,
\]
which is is the critical hyperbola of Mitidieri~\cite{r30}
and Vorst~\cite{r37} for $a=b=0$. If $\alpha+\beta\le N-2$, then Serrin et al.~\cite{r35} proved the existence of positive radial solutions of system \eqref{eq:w-system} for $a=b=0$, Bidaut-V\'eron et al.~\cite[Theorem~1.4(i)]{r2} also obtained the radial existence for $a,b>-2$. In $\R^3$, Phan~\cite[Theorem~1.1]{r34} proved Liouville-type theorem for bounded positive solutions in the subcritical range $\alpha+\beta>N-2$ with $a,b>-2$ (also see \cite[Theorem~1]{r22} for $a,b\ge0$), Li et al.~\cite{r27} removed this boundedness assumption. For $N\ge 4$,  OpenAI \cite{r33} gave optimal Liouville-type results.

In this paper, we study stable positive classical solutions of the system \eqref{eq:w-system}. The stable solutions are defined as following.

\begin{definition}\label{def:stable}
Let $(u,v)$ be a positive classical solution of \eqref{eq:w-system}.
\renewcommand{\labelenumi}{\textup{(\roman{enumi})}}
\begin{enumerate}
\item If for any ball $B\subseteq\R^N$, there exists a pair of positive functions $\phi,\psi\in C(B)\cap C^2(B\setminus\{0\})$ satisfying
\begin{equation}\label{eq:stability}
\begin{cases}
-\Delta\phi\ge p|x|^av^{p-1}\psi,\\
-\Delta\psi\ge q|x|^bu^{q-1}\phi
\end{cases}
\end{equation}
in $B$, then we call $(u,v)$ to be \emph{globally stable}.
\item If there exist $R_0>0$ and a pair of positive functions $\phi,\psi\in C^2\big(\{x\in\R^N:|x|>R_0\}\big)$ satisfying \eqref{eq:stability} in $\{x\in \R^N: |x|>R_0\}$, then we call $(u,v)$ to be \emph{stable outside a compact set}.
\end{enumerate}
\end{definition}

For simplicity, we  use \emph{exterior stability} to replace \emph{stability outside a compact set}. In Section~\ref{sec:w-global-stability}, we will show that \emph{global stability} defined in Definition \ref{def:stable} implies \emph{exterior stability}.

If $a=b$, $p=q$ and $u=v$, then system \eqref{eq:w-system} is reduced to 
\begin{equation}\label{eq:w-eqation}
    -\Delta u=|x|^au^p.
\end{equation}
For $a=0$, 
Joseph and Lundgren~\cite{r26} studied the radial solutions and introduced
\[
p_{\rm JL}(N)=
\begin{cases}
+\infty, &N\le10,\\[2pt]
1+\dfrac{4}{N-4-2\sqrt{N-1}}, &N\ge11,
\end{cases}
\]
Farina proved that every subcritical solution in $\R^n$ which is stable outside a compact set is trivial in \cite[Theorem~2.3]{r19} and 
also in~\cite{r20} gave the following optimal classification:
\[
\begin{aligned}
\text{$\exists$ nontrivial global stable solutions}&\iff p\ge p_{\rm JL}(N),\\
\text{$\exists$ nontrivial exterior stable solutions}&\iff
p=\frac{N+2}{N-2}\quad\text{or}\quad p\ge p_{\rm JL}(N),
\end{aligned}
\]
Chen et al.~\cite{r8} studied the existence of stable solutions with $p$ near $p_{JL}(N-1)$. For more general nonlinearities with $a=0$, see Bahri  et al. \cite{r1}, Cabr\'e  et al. \cite{r3}, Dancer~\cite{r11} and Dupaigne et al.~\cite{r16} for related classical results. If $a\neq 0$, Dancer  et al.~\cite{r12} proved optimal classification for stable solutions, Wang~ et al.~\cite{r38} classified weak solutions of finite Morse index,  Du et al.~\cite{r15} investigated stable solutions of weighted divergence forms.

If $\alpha+\beta>N-2$ ($\alpha$ and $\beta$ are defined in \eqref{eq:w-exponents}), Mtiri et al.~\cite[Theorem~1.1]{r32} showed that positive solutions stable outside a compact set are trivial. If $\alpha+\beta<N-2$, define
\[
\lambda=\alpha(N-2-\alpha),\quad \mu=\beta(N-2-\beta)
\]
and
\[
\Gamma=pq\lambda\mu,\quad
H=\frac{(N-2)^2-(\alpha-\beta)^2}{4}.
\]
For $a=b=0$, Chen et al. \cite[Theorem~1.2]{r5} introduced the Joseph--Lundgren curve $\Gamma=H^2$ and obtained optimal classification for stable radial solutions with $p,q\ge1$, Cowan \cite[Theorem~1]{r9} excluded globally stable positive solutions with $p,q\ge2$ and $N\le 10$, Hajlaoui et al. \cite[Theorem~1.1]{r23} extended Cowan's result to $p,q>4/3$, Dupaigne et al. \cite{r18} not only extended Cowan's result to $p,q\ge1$, but also used $\Gamma= H^2$ to classify asymptotically homogeneous solutions of exterior stability with $N\ge11$ and $p,q\ge1$. For $a,b\ge0$ and $p,q\ge1$, Fazly et al. \cite[Theorem~4]{r22} obtained the nonexistence of positive stable solutions when $0\le a-b\le(N-2)(p-q)$ and $N$ is bounded by some positive constants depending only on $p$ and $q$, Devine et al.~\cite[Theorem~1.1]{r14} proved that each regular radial component divided by its singular counterpart increases~to~one with $N\ge11$, $a,b\ge0$, $p,q\ge1$ and $\Gamma\le H^2$. For $a,b>-2$, some nonexistence results for positive stable solutions were established by Zou et al.~in \cite{r24}.

The aims of this paper is to give optimal classification for stable positive classical solutions of the system \eqref{eq:w-system} without  assumptions of radial symmetry, integrability at infinity or asymptotic homogeneity. We first classify  global stable positive classical solutions.

\begin{theorem}\label{thm:weighted-complete}
Suppose $N\ge3$, $p,q>0$ and $pq>1$. Then system \eqref{eq:w-system} has a globally stable positive classical solution if and only if $a,b>-2$, $\alpha+\beta<N-2$ and
\begin{equation}\label{eq:global-threshold}
pq\alpha\beta(N-2-\alpha)(N-2-\beta)
\le\left(\frac{(N-2)^2-(\alpha-\beta)^2}{4}\right)^2.
\end{equation}
\end{theorem}

For solutions stable outside a compact set, we have
\begin{theorem}\label{thm:exterior}
Assume $N\ge3$, $p,q>0$ and $pq>1$. Then system \eqref{eq:w-system} has a positive classical solution which is stable outside a compact set if and only if $a,b>-2$ and
\begin{equation}\label{eq:ext-threshold}
 \alpha+\beta=N-2\quad\text{or}\quad \alpha+\beta<N-2\ \text{and \eqref{eq:global-threshold} holds}.
\end{equation}
\end{theorem}

Our Theorem \ref{thm:weighted-complete} and Theorem \ref{thm:exterior} give optimal classification for positive classical solutions which are globally stable and are stable outside a compact set respectively.
\begin{remark}\label{rmk:extend}
Noting that when $a=b=0$ and $p=q$, we have 
\[
\alpha=\beta=2/(p-1)
\] 
and
\[
 \Gamma\le H^2
 \quad\Longleftrightarrow\quad
 p\alpha(N-2-\alpha)\le\frac{(N-2)^2}{4}
 \quad\Longleftrightarrow\quad p\ge p_{\rm JL}(N),
\]
where $p_{JL}(N)$ is defined by Joseph and Lundgren in~\cite{r26}. Hence Theorem \ref{thm:weighted-complete} and Theorem \ref{thm:exterior} extend the optimal classification in \cite{r20} to system \eqref{eq:w-system}.
\end{remark}


There are two main difficulties arising in the proofs of these classification results. Firstly, the coefficient 
\[
 \frac{N+a}{p+1}+\frac{N+b}{q+1}-(N-2)
 =\frac{(pq-1)(\alpha+\beta+2-N)}{(p+1)(q+1)}
\]
used to prove H\'{e}non-Lane-Emden conjecture in \cite[Section~6]{r33} is negative. Secondly, comparing with the scale equation we need to deal the term $\alpha-\beta$ in many different coefficients obtained from the stability inequalities.

\medskip
\noindent\textbf{Outline of the proofs of Theorem~\ref{thm:weighted-complete} and Theorem~\ref{thm:exterior}.}
We first use the stability condition to prove the following important inequality 
\[
 q\int_\Omega |x|^b u^{q-1}w^2\dd x
 \le\frac1p\int_\Omega |x|^{-a}v^{1-p}|\Delta w|^2\dd x
\]
for $w\in H^2(\Omega)\cap H^1_0(\Omega)$ whenever $(u,v)$ is stable and positive in the smooth domain $\Omega\subseteq\R^N\setminus\{0\}$ (see  \eqref{eq:dirichlet-stability} in Lemma \ref{lem:stability-test}), and show that global stability implies exterior stability (see Lemma \ref{lem:global-to-exterior}). We then make full use of \eqref{eq:dirichlet-stability} to show globally stable positive classical solutions have some kinds of energy decay and satisfy $\alpha+\beta<N-2$ (see Proposition \ref{prop:growth}), and combine Lemma \ref{lem:global-to-exterior} to find that the necessary conditions in Theorem \ref{thm:exterior} implies the necessary conditions in Theorem \ref{thm:weighted-complete} (see $(i)$ of Remark \ref{rmk:tansform}).

For positive classical  solutions of  exterior stability,  we first make full use of \eqref{eq:dirichlet-stability} to deduce
\[
 M_j=\int_{2^j<r<2^{j+1}}
 \big[(r^\alpha u)^{q+1}+(r^\beta v)^{p+1}\big]\frac{\dd x}{r^N}
\]
is bounded (see Lemma \ref{lem:ext-annuli}), show that $M_j\to0$ as $j\to \infty$ implies $M_j=O(2^{-\nu j})$ for any $0<\nu<N-2-\max\{\alpha,\beta\}$ if $\sigma=N-2-\alpha-\beta>0$ (see Lemma \ref{lem:ext-bootstrap}), and use the lemma obtained form Rellich–Pohozaev identity (see Lemma \ref{lem:ext-pohozaev}) to prove $0<\limsup_{j\to\infty}M_j<\infty$ (see Proposition \ref{prop:nonvanishing}). Then with the help of stability inequality in $\R\times\Sph$, we prove $M_j$ does tend to zero as $j\to \infty$ (see Proposition \ref{prop:decay}). Finally, by the Liouville-type results in \cite{r33}, Proposition \ref{prop:nonvanishing} and Proposition \ref{prop:decay}, we prove the necessary conditions in Theorem \ref{thm:exterior}, which implies the necessary conditions in Theorem \ref{thm:weighted-complete}.

For the existence of stable positive classical solutions, we use the radial solutions given by Bidaut-V\'eron and Giacomini~\cite{r2}. Then we adopt the arguments of Devine and Karageorgis~\cite{r14} to show that above or on the Joseph--Lundgren curve the Fr\'{e}chet derivatives of energy functionals have positive kennel and on the critical hyperbola the Fr\'{e}chet derivatives of energy functionals have positive kennel near infinity (see Section \ref{sec:w-existence}), and hence prove the sufficient parts of Theorem \ref{thm:weighted-complete} and Theorem \ref{thm:exterior}.

The rest of this paper is organized as follows. In section \ref{sec:stability}, we give some preliminaries and an important stability inequality; in section \ref{sec:nonexist}, we prove some kinds of energy estimates for stable solutions; in section \ref{sec:JL}, we show the energy sequence on the annuli $A(2^j, 2^{j+1})$ tends to zero, and prove the necessary conditions in Theorem \ref{thm:weighted-complete} and Theorem \ref{thm:exterior}; and finally in section \ref{sec:w-existence}, we establish some existence results for stable positive classical solutions and prove the sufficient parts of Theorem \ref{thm:weighted-complete} and Theorem \ref{thm:exterior}.

\section{Preliminaries}\label{sec:stability}
Let 
\[
B_R(z)=\{x\in\R^N:|x-z|<R\},~~B_R=B_R(0),~~ \omega_N=|B_1|,~~ 
\Sph=\partial B_1
\]
and 
\[
A(\rho,R)=B_R\setminus\overline{B_\rho}
\]
for $0<\rho<R$. And by \cite{r27}, we assume $a,b>-2$ and $u,v>0,~x\in \R^N$ in the rest of this paper.

\subsection{Scaling and notations}\label{sec:notation}
For $R>0$, define
\[
 u_R(x)=R^\alpha u(Rx)~~\mbox{and}~~ v_R(x)=R^\beta v(Rx),
\]
where $\alpha$ and $\beta$ are defined in \eqref{eq:w-exponents}. Then $(u_R,v_R)$ also solves \eqref{eq:w-system} for any $R>0$. Let
\begin{equation}\label{eq:constants}
\begin{aligned}
c&=(N-2)/2,~~~&\delta&=(\alpha-\beta)/2,~~~&\lambda&=\alpha(N-2-\alpha),\\
\mu&=\beta(N-2-\beta),~~~&H&=c^2-\delta^2,~~~&\Gamma&=pq\lambda\mu.
\end{aligned}
\end{equation}
If $\alpha+\beta<N-2$, then $0<\alpha,\beta<2c$, $|\delta|<c$ and $\lambda,\mu,H>0$.

For any bounded domain $\Omega$, changing variables yields
\begin{equation}\label{eq:energy-scale}
\int_{R\Omega}(|x|^bu^{q+1}+|x|^av^{p+1})\dd x
=R^{N-2-\alpha-\beta}\int_{\Omega}
(|x|^bu_R^{q+1}+|x|^av_R^{p+1})\dd x .
\end{equation}

\subsection{The stability inequality}\label{sec:w-global-stability}

Let $\Omega$ be a smooth bounded domain. And as in
\cite[Section~1.1 and Section~6.6]{r28}, let $G_\Omega$ be the Dirichlet Green function of $-\Delta$. For $h\in L^2(\Omega)$, we introduce the function $w$ (see \cite{r32}, \cite{r18} and \cite{r31})
\[
 w(x)=(\mathcal G_\Omega h)(x)=\int_\Omega G_\Omega(x,y)h(y)\dd y\in H^2(\Omega)\cap H^1_0(\Omega),
\]
which is a solution of
\begin{equation*}
\begin{cases}
\begin{aligned}
    -\Delta w&=h,~~\mbox{in}~\Omega\\
     w&=0,~~~\mbox{on}~\partial\Omega.
\end{aligned}
\end{cases}
\end{equation*}

\begin{lemma}\label{lem:stability-test}
Suppose $A=pr^av^{p-1}$ and $B=qr^bu^{q-1}$ are smooth and positive
on $\overline\Omega$. If $\phi,\psi\in C^2(\Omega)$ are positive and
satisfy \eqref{eq:stability} in $\Omega$, then for any $w\in H^2(\Omega)\cap H^1_0(\Omega)$ we have
\begin{equation}\label{eq:dirichlet-stability}
 q\int_\Omega r^b u^{q-1}w^2\dd x
 \le\frac1p\int_\Omega r^{-a}v^{1-p}|\Delta w|^2\dd x .
\end{equation}
\end{lemma}

\begin{proof}
After a translation, we assume that $\Omega$ lies in a half-space. Since $A,B$ are
smooth and positive in $\Omega$, \cite[Lemma~2.5]{r7} applies in any smooth
$D\subseteq\Omega$. By the symmetry of $G_D$, we have
\[
 \|\sqrt B\,\mathcal G_D\sqrt A\|_{2\to2}
 =\|\sqrt A\,\mathcal G_D\sqrt B\|_{2\to2}\le1
\]
and
\[
|w|=|\mathcal G_\Omega(-\Delta w)|\le\mathcal G_\Omega |\Delta w|.
\]
Applying above bound to $h/\sqrt A$, we deduce
\begin{align*}
 \int_\Omega Bw^2\dd x
 &\le\int_\Omega B(\mathcal G_\Omega h)^2\dd x\\
 &=\lim_{D\to\Omega}\int_D B(\mathcal G_Dh)^2\dd x
 \le\int_\Omega\frac{|\Delta w|^2}{A}\dd x .\qedhere
\end{align*}
\end{proof}

\begin{remark}
Assume that $a=b=0$, $q=1$. Then by Lemma \ref{lem:stability-test}, we have
\[
 \Delta^2v=v^p~~\mbox{and}~~
 p\int_\Omega v^{p-1}w^2\dd x\le\int_\Omega|\Delta w|^2\dd x,
\]
which is vital in the proofs of \cite{r13}.
\end{remark}

In $\overline{B_j}$, we choose
$m_j>0$  that are below both components of a pair satisfying \eqref{eq:stability}
in $B_{2j}$. Monotone iteration with boundary data $(m_j,m_j)$ gives
a positive solution $(\phi_j,\psi_j)$ in $B_j$
(see~\cite[proof of Proposition~3.18]{r24}).
As in \cite[proof of Lemma~2.5]{r7}, divide both components by
$\phi_j(0)+\psi_j(0)$ and let $W_j=\phi_j+\psi_j$. Then we have $W_j(0)=1$ and
\[
 -\Delta\phi_j=A\psi_j,\qquad -\Delta\psi_j=B\phi_j,\qquad
 0\le-\Delta W_j\le(A+B)W_j .
\]
Since $a,b>-2$, $A+B\in L^s_{\rm loc}(\R^N)$ for some $s>N/2$.
Harnack's inequality for $W_j$ and interior $W^{2,s}$ estimates give
a subsequence of $(\phi_j,\psi_j)$ converging locally uniformly to a distributional solution $(\phi,\psi)$ of \eqref{eq:stability} in $\R^N$. Since $\phi(0)+\psi(0)=1$,
the strong minimum principle gives $\phi,\psi>0$ in $\R^N$ and also $\phi,\psi\in C(\R^N)\cap C^2(\R^N\setminus\{0\})$.  Hence we have
\begin{lemma}\label{lem:global-to-exterior}
    Global stability implies exterior stability.
\end{lemma}

\subsection{Newton potentials and integral estimates}\label{sec:green}

Let 
\[
K(x)=\frac{|x|^{2-N}}{N(N-2)\omega_N}
\]
for $x\ne0$, and
\[
f(x)=|x|^bu^q(x),~~ ~~g(x)=|x|^av^p(x),
\]
\[
f_R(x)=R^{\beta+2}f(Rx),~~g_R(x)=R^{\alpha+2}g(Rx).
\]
By \cite{r27}, we have
\begin{gather}
 u=K*g,\qquad v=K*f \qquad\text{in }\R^N,\label{eq:newton}\\
 \int_{B_R}g\dd x\le CR^{N-2-\alpha},\qquad
 \int_{B_R}f\dd x\le CR^{N-2-\beta}\label{eq:source-masses}
\end{gather}
for any $R>0$ with $C=C(N,p,q,a,b)$. And by \cite{r33}, we deduce
\begin{equation}\label{eq:tails}
 \int_{|x-y|\ge\ell}K(x-y)(f+g)(y)\dd y\le C_L\ell^{2-N}
\end{equation}
for any $x\in B_L$, $L\ge1$ and $0<\ell\le1$.

Let 
\[
\dd\pi=f(x)K(x-y)g(y)\dd x\dd y
\]
as in \cite[Section~3]{r33}.
For any measurable function $\eta\ge0$, Tonelli's theorem implies
\[
 \iint\eta(x)\dd\pi=\int_{\R^N}\eta fu\dd x,\qquad
 \iint\eta(y)\dd\pi=\int_{\R^N}\eta gv\dd x .
\]

If \eqref{eq:stability} holds in a smooth domain $\Omega\subseteq\R^N\setminus\{0\}$,
then for any $h,k\in L^2(\Omega)$, by Cauchy--Schwarz inequality and
\eqref{eq:dirichlet-stability} with $w=\mathcal G_\Omega k$ we have
\begin{equation}\label{eq:potential-test}
\begin{aligned}
\left|\int_\Omega h\,\mathcal G_\Omega k\dd x\right|^2
&\le\int_\Omega r^{-b}u^{1-q}h^2\dd x
     \int_\Omega r^bu^{q-1}(\mathcal G_\Omega k)^2\dd x\\
&\le\frac1{pq}\int_\Omega r^{-b}u^{1-q}h^2\dd x
              \int_\Omega r^{-a}v^{1-p}k^2\dd x.
\end{aligned}
\end{equation}
Noting that
\[
 0\le K(x-y)-G_{A(\rho,R)}(x,y)
 \le C\left[R^{2-N}+|y|^{2-N}(\frac{\rho}{|x|})^{N-2}\right]
\]
for $2\rho<|y|<\frac{R}{2}$ with $4\rho<R$ and $C$ being independent on $\rho$ and $R$, by monotone convergence theorem we know \eqref{eq:potential-test} holds in $\R^N$ with $\mathcal G_\Omega k$ being replaced by  $K*k$ for $h,k\ge0$ and for any globally stable solution $(u,v)$.

\section{Energy estimates for stable solutions}\label{sec:nonexist}

For $j\in\mathbb Z$, let $A_j=A(2^j,2^{j+1})$,
$\sigma=N-2-\alpha-\beta$ and
\begin{equation}\label{eq:dyadic-energy}
 M_j=\int_{A_j}\big[(r^\alpha u)^{q+1}+(r^\beta v)^{p+1}\big]
             \frac{\dd x}{r^N}
    =\int_{A_j}(fu+gv)\frac{\dd x}{r^\sigma}.
\end{equation}
We will study the properties of $M_j$ in this section.
\subsection{Energy estimates on balls and annuli}\label{sec:polar}

In order to prove energy estimates on balls and annuli, we make full use of \eqref{eq:potential-test} (for the case of $a=b=0$, see \cite{r21} and \cite{r23}).

\begin{proposition}\label{prop:growth}
Suppose that $pq>1$ and $(u,v)$ is a globally stable positive classical solution of system \eqref{eq:w-system}. Then $\alpha+\beta<N-2$ and 
\begin{equation}\label{eq:w-ball}
 \int_{B_R}\bigl(|x|^b u^{q+1}+|x|^a v^{p+1}\bigr)\dd x
 \le CR^{N-2-\alpha-\beta}
\end{equation}
for any $R>0$, where $C=C(N,p,q,a,b)>0$. If $a=b=0$, the same estimate holds in every ball $B_R(z)$.
\end{proposition}
\begin{proof}
For $\chi\in C_c^\infty$ with $\chi\ge0$, let $h=\chi f$, $k=\chi g$ and
\[
\mathcal E_\chi=\int\chi^2(fu+gv)\dd x.
\]
Then by \eqref{eq:potential-test}, we have
\begin{equation}\label{eq:tested-potential}
 \sqrt{pq}\iint\chi(x)\chi(y)\dd\pi
 \le\left(\int\chi^2fu\dd x\int\chi^2gv\dd x\right)^{\frac{1}{2}}
 \le\tfrac12\mathcal E_\chi .
\end{equation}
Noting $\iint(\chi(x)^2+\chi(y)^2)\dd\pi=\mathcal E_\chi$, we deduce
\begin{equation}\label{eq:cutoff}
 \begin{aligned}
 \big(1-\frac{1}{\sqrt{pq}}\big)\mathcal E_\chi
 &\le\mathcal E_\chi-2\iint\chi(x)\chi(y)\dd\pi\\
 &=\iint(\chi(x)-\chi(y))^2\dd\pi .
 \end{aligned}
\end{equation}

Take $\chi=\sqrt\eta$, where $\eta$ is the cutoff function given in
\cite[Section~3]{r33}.
The proofs of \cite[Lemma~3.2]{r33} imply
\[
 \iint(\chi(x)-\chi(y))^2\dd\pi
 \le\iint|\eta(x)-\eta(y)|\dd\pi
 \le\varepsilon\mathcal E_\chi+C_\varepsilon .
\]
Hence for $0<\varepsilon<1-(pq)^{-1/2}$, we obtain
\[
 \big(1-\frac{1}{\sqrt{pq}}-\varepsilon\big)\mathcal E_\chi\le C_\varepsilon~~\mbox{and}~~
 \int_{B_1}(fu+gv)\dd x\le\mathcal E_\chi .
\]
Applying this to $(u_R,v_R)$, by \eqref{eq:energy-scale} we have
\[
 R^{-\sigma}\int_{B_R}(fu+gv)\dd x
 =\int_{B_1}(f_Ru_R+g_Rv_R)\dd x\le C,
\]
where $C=C(N,p,q,a,b)>0$. For $a=b=0$, translation gives the same estimate in any ball $B_R(z)$.

Letting $R\to\infty$, we deduce that $\sigma\ge0$. If $\sigma=0$, then we have
\[
0<\iint\dd\pi<\infty.
\]
Hence choosing a sequence $\{\chi_n\}_{n=1}^\infty$ which is strictly monotonic increasing to $1$ in $\R^N$, by \eqref{eq:tested-potential} we deduce
\[
 \sqrt{pq}\iint\dd\pi\le\iint\dd\pi,
 \quad pq\le1,
\]
which is a contradiction. Thus $\alpha+\beta<N-2$.
\end{proof}

 Before proceeding, we give some comments for Proposition \ref{prop:growth}.
\begin{remark}\label{rmk:tansform}
(i). According to Lemma \ref{lem:global-to-exterior} and Proposition \ref{prop:growth}, in order to prove the necessary conditions in Theorem \ref{thm:weighted-complete} we only need to show the necessary conditions in Theorem \ref{thm:exterior}.\\
(ii) For $a=b=0$, $p=q$ and $u=v$, the power of $R$ in \eqref{eq:w-ball}
is $N-\frac{2(p+1)}{p-1}$ which is the same as in \cite[Proposition~2.4]{r19}.
\end{remark}

By $(i)$ of Remark \ref{rmk:tansform}, we only consider  solutions of exterior stability in the rest of this section and next section.

\begin{lemma}\label{lem:ext-annuli}
Exterior stability implies $\sup\limits_{j\in\mathbb Z}M_j<\infty$.
\end{lemma}
\begin{proof}
Let $\Omega=A(\frac{1}{2},4)$, $R_0,\phi,\psi$ be given in \textup{(ii)} of  Definition~\ref{def:stable}, 
\[
 (\phi_R,\psi_R)=(R^\alpha\phi(R\,\cdot),R^\beta\psi(R\,\cdot)),~~
 \dd\pi_R=f_R(x)K(x-y)g_R(y)\dd x\dd y
\]
and
\[
 \mathcal E_{\chi,R}=\int_{\R^N}\chi^2(f_Ru_R+g_Rv_R)\dd x
\]
for any $R>0$. Choose $\rho\in C_c^\infty(\Omega)$ with $0\le\rho\le1$  and $\rho=1$ in $A(1,2)$, and define
\[
S=\operatorname{supp}\rho,\quad\chi=\rho^N.
\]

If $R>2R_0$, then we have
\[
 R\Omega\subset\{r>R_0\},
\]
and by \eqref{eq:w-exponents}, we know $(\phi_R,\psi_R)$ satisfies \eqref{eq:stability} with $(u,v)$ being replaced by $(u_R,v_R)$
in $\Omega$. Taking $h=\chi f_R$ and $k=\chi g_R$ in \eqref{eq:potential-test} and expanding as in
\eqref{eq:cutoff}, we deduce that
\[
\begin{aligned}
 \big(1-\frac{1}{\sqrt{pq}}\big)\mathcal E_{\chi,R}
 &\le\iint(\chi(x)-\chi(y))^2\dd\pi_R\\
 &\quad+2\iint_{S\times S}\chi(x)f_R(x)[K(x-y)-G_\Omega(x,y)]
                      \chi(y)g_R(y)\dd x\dd y .
\end{aligned}
\]
For $x,y\in S$ with $x\ne y$, the fact that $\Delta_x\big(K(x-y)-G_\Omega(x,y)\big)=0$ yields
\[
 0\le K(x-y)-G_\Omega(x,y)
 \le \sup_{z\in\partial\Omega,\,w\in S}K(z-w)\le CK_0
\]
and the mean value theorem and Young's inequality imply that
\[
\begin{aligned}
 |\chi(x)-\chi(y)|^2
 &\le N^2\max\{\rho(x),\rho(y)\}^{2N-2}|\rho(x)-\rho(y)|^2\\
 &\le\varepsilon(\chi(x)^2+\chi(y)^2)
       +C_\varepsilon|\rho(x)-\rho(y)|^{2N},\\
 |\rho(x)-\rho(y)|^{2N}K(x-y)
 &\le C\min\{1,|x-y|^{2N}\}K(x-y)\le C K_0(x-y),
\end{aligned}
\]
where $K_0=\min\{1,K\}$ and $C=C(N,p,q,a,b,\epsilon)>0$.
Hence for $0<\varepsilon<1-\frac{1}{\sqrt{pq}}$, by \eqref{eq:source-masses} we have
\begin{equation}\label{eq:annular-cutoff}
 \int_{A(1,2)}(f_Ru_R+g_Rv_R)\dd x
 \le C\int_S\big[f_R(K_0*g_R)+g_R(K_0*f_R)\big]\dd x \le C
\end{equation}
with $C=C(N,p,q,a,b)>0$. Thus for $R=2^j>2R_0$ with $j\gg1$, by \eqref{eq:source-masses}, \eqref{eq:dyadic-energy} and \eqref{eq:annular-cutoff} we have
\[
 M_j=\int_{A(1,2)}r^{-\sigma}(f_Ru_R+g_Rv_R)\dd x\le C .
\]
By the continuity of $(u,v)$ at zero, we also deduce
\[
M_j=O(2^{j\alpha(q+1)}+2^{j\beta(p+1)})
\]
as $j\to-\infty$. Therefore, we prove this lemma.
\end{proof}

\subsection{Decay of the annular energy}\label{sec:ext-proof}

Suppose that $\sigma>0$. Then \eqref{eq:dyadic-energy} implies that
\[
 2^{j\sigma}M_j\le\int_{A_j}(fu+gv)\dd x\le 2^{(j+1)\sigma}M_j .
\]
Hence in order to show stable solutions are of finite energy, we may need to prove $M_j$ have exponential decays.

\begin{lemma}\label{lem:ext-bootstrap}
Assume $\alpha+\beta<N-2$ and $(u,,v)$ is a positive classical solution of system \eqref{eq:w-system} which is stable outside a compact set. If $M_j\to0$ as $j\to\infty$, then 
\[
M_j=O(2^{-\nu j})
\]
for every $0<\nu<N-2-\max\{\alpha,\beta\}$ and for $j\gg1$. In particular,
\begin{equation}\label{eq:ext-physical-finite}
 \int_{\R^N}(|x|^bu^{q+1}+|x|^av^{p+1})\dd x<\infty .
\end{equation}
\end{lemma}

\begin{proof}
Let $j\gg 1$ such that $R=2^j>2R_0$. By \eqref{eq:annular-cutoff}, we have
\[
 M_j\le C\int_S\big[f_R(K_0*g_R)+g_R(K_0*f_R)\big]\dd x,
\]
where $S=\operatorname{supp}\rho\subseteq A(\frac{1}{2},4)$ and $K_0=\min\{1, K\}$ are given in the proofs of Lemma \ref{lem:ext-annuli}.  Noting 
\[
\int_{R^{-1}A_\ell}|y|^{-N}\dd y=|\Sph|\log 2~~\mbox{and}~~RS\subset\{2^{j-1}<|x|<2^{j+2}\},
\]
by H\"older's inequality we have
\begin{equation}\label{eq:ext-bootstrap-f&g}
     \int_S f_R\dd x\le C\sum_{|i-j|\le1}M_i^{q/(q+1)},\qquad
 \int_S g_R\dd x\le C\sum_{|i-j|\le1}M_i^{p/(p+1)}
\end{equation}
and
\[
\begin{aligned}
 \int_{R^{-1}A_\ell}g_R(y)\dd y
 &=\int_{R^{-1}A_\ell}|y|^{N-2-\alpha}
   \big[(R|y|)^\beta v(Ry)\big]^p\frac{\dd y}{|y|^N}
 \le C2^{(N-2-\alpha)(\ell-j)}M_\ell^{p/(p+1)},\\
 \int_{R^{-1}A_\ell}f_R(y)\dd y
 &=\int_{R^{-1}A_\ell}|y|^{N-2-\beta}
   \big[(R|y|)^\alpha u(Ry)\big]^q\frac{\dd y}{|y|^N}
 \le C2^{(N-2-\beta)(\ell-j)}M_\ell^{q/(q+1)},
\end{aligned}
\]
where $C=C(N,p,q,a,b)>0$. Hence for $x\in S$ and $y\in R^{-1}A_\ell$, we conclude
\begin{equation}\label{eq:ext-bootstrap-g-l}
\begin{aligned}
    K_0(x-y)\le C(1+|y|)^{2-N}
 \le C\min\{1,2^{(2-N)(\ell-j)}\},\\
 \int_{R^{-1}A_\ell}K_0(x-y)g_R(y)\dd y
 \le C M_\ell^{p/(p+1)}
 \begin{cases}
 2^{-(N-2-\alpha)(j-\ell)},&\ell\le j,\\
 2^{-\alpha(\ell-j)},&\ell>j
 \end{cases}
\end{aligned}
\end{equation} 
and
\begin{equation}\label{eq:ext-bootstrap-f-l}
 \int_{R^{-1}A_\ell}K_0(x-y)f_R(y)\dd y
 \le C M_\ell^{q/(q+1)}
 \begin{cases}
 2^{-(N-2-\beta)(j-\ell)},&\ell\le j,\\
 2^{-\beta(\ell-j)},&\ell>j.
 \end{cases}
\end{equation}
Let $\kappa'=\min\{\alpha,\beta\}$ and $\kappa=N-2\kappa'$. By \eqref{eq:annular-cutoff}, \eqref{eq:ext-bootstrap-f&g}, \eqref{eq:ext-bootstrap-g-l} and \eqref{eq:ext-bootstrap-f-l}, we deduce
\begin{equation}\label{eq:ext-feedback}
\begin{aligned}
 M_j&\le C\sum_{|i-j|\le1}\sum_{\ell\in\mathbb Z} k_{j-\ell}
 \big(M_i^{q/(q+1)}M_\ell^{p/(p+1)}
      +M_i^{p/(p+1)}M_\ell^{q/(q+1)}\big)
\end{aligned}
\end{equation}
with
\begin{equation*}
\begin{aligned}
 k_m&=\begin{cases}
  2^{-\kappa m},&m\ge0,\\
  2^{\kappa' m},&m<0 
 \end{cases}
\end{aligned}
\end{equation*}
and $C=C(N,p,q,a,b)>0$.

By the assumption, we know that
\[
 s_J:=\sup_{i\ge J}M_i\to0~\mbox{as}~J\to \infty~~\mbox{and}~~
 \theta=\frac{q}{q+1}+\frac{p}{p+1}-1>0 .
\]
If $j>J$ and $|i-j|\le1$, then $i\ge J$. And by Lemma~\ref{lem:ext-annuli}, we have
\[
 M_i^{q/(q+1)}M_\ell^{p/(p+1)}
 \le \max\{M_i,M_\ell\}^{1+\theta}\le
 \begin{cases}
 C,&\ell<J,\\
 s_J^\theta(M_i+M_\ell),&\ell\ge J
 \end{cases}
\]
and
\[
 M_i^{p/(p+1)}M_\ell^{q/(q+1)}
 \le
 \begin{cases}
 C,&\ell<J,\\
 s_J^\theta(M_i+M_\ell),&\ell\ge J.
 \end{cases}
\]
Noting
\[
 \sum_m k_m<\infty,~~~\sum_{\ell<J}k_{j-\ell}=\frac{2^{-\kappa(j-J)}}{2^\kappa-1}~~\mbox{and}~~
 \sum_{|i-j|\le1}M_i\le
 \frac{\sum_{\ell\ge J}k_{j-\ell}M_\ell}{\min_{|m|\le1}k_m},
\]
by \eqref{eq:ext-feedback} we deduce that
\begin{equation}\label{eq:ext-linear-iteration}
 M_j\le C_J2^{-\kappa(j-J)}
   +\eta_J\sum_{\ell\ge J} k_{j-\ell}M_\ell
\end{equation}
for any $j\ge J$, where $C_J$ may be enlarged to include $j=J$ and $\eta_J=Cs_J^\theta\longrightarrow0 $ as $J\to +\infty$.

We now fix $0<\nu<\kappa$ and choose $J$ large enough such that
\[
 4\eta_J\le\min\{1-2^{-\kappa},\,1-2^{-\kappa'},\,1-2^{\nu-\kappa}\}.
\]
Applying the discrete Gronwall's inequality
\cite[Lemma~5.3, arXiv version]{KillipVisan} to \eqref{eq:ext-linear-iteration}, $x_k=M_{J+k}$, $(\gamma,\gamma',\rho)=(\kappa,\kappa',\nu)$ and $\|x\|_{\ell^\infty}=s_J$, we have
\[
 M_{J+k}\le(4C_J+s_J)2^{-\nu k}~~\mbox{and}~~ M_j=O(2^{-\nu j}).
\]

Let $\sigma<\nu<\kappa=\sigma+\kappa'$. By the continuity of $(u,v)$ at the origin and $a,b>-2$, 
\[
\int_{|r|\le 2^J}(fu+gv)\dd x<\infty
\]
and by exponential decay estimates,
\[
 \int_{r>2^J}(fu+gv)\dd x
 \le 2^\sigma\sum_{j\ge J}2^{j\sigma}M_j
 \le C_\nu\sum_{j\ge J}2^{-(\nu-\sigma)j}<\infty .
\]
Therefore, we prove this lemma.
\end{proof}

If $(u,v)$ is a positive classical solution of system \eqref{eq:w-system} satisfying \eqref{eq:ext-physical-finite}, then by Rellich--Pohozaev identity (see \cite{r30} 
and \cite {r34} in balls) we deduce
\[
 \left(\frac{N+b}{q+1}+\frac{N+a}{p+1}-(N-2)\right)\int uf
  =\left(\frac{N+b}{q+1}+\frac{N+a}{p+1}-(N-2)\right)\int vg=0.
\]
Hence we have

\begin{lemma}\label{lem:ext-pohozaev}
Suppose that $(u,v)$ is a positive classical solution of system \eqref{eq:w-system} and satisfies \eqref{eq:ext-physical-finite}. Then 
\[
\alpha+\beta=N-2.
\]
\end{lemma}

By Lemme \ref{lem:ext-annuli}, Lemma \ref{lem:ext-bootstrap} and Lemma \ref{lem:ext-pohozaev}, we have

\begin{proposition}\label{prop:nonvanishing}
Let $\alpha+\beta<N-2$ and $(u,v)$ is a positive classical solution of system \eqref{eq:w-system} which is stable outside a compact set. Then
\begin{equation}\label{eq:nonvanishing}
 0<\limsup_{j\to\infty}M_j<\infty.
\end{equation}
\end{proposition}

In the next section, we will show $\lim\limits_{j\to\infty}M_j=0$ for solutions which are stable outside a compact set, and obtain a contradiction.

\section{Nonexistence below the Joseph--Lundgren curve}\label{sec:JL}

Recall from \eqref{eq:constants} that
\[
 c=\frac{N-2}{2},\quad \delta=\frac{\alpha-\beta}{2},\quad
 H=c^2-\delta^2,\quad \Gamma=pq\,\underbrace{\alpha(2c-\alpha)}_{\lambda}
                         \underbrace{\beta(2c-\beta)}_{\mu}.
\]
We will first prove
\begin{proposition}\label{prop:decay}
Suppose $\alpha+\beta<N-2$ and $\Gamma>H^2$.
If $(u,v)$ is a positive classical solution which is stable outside a compact set, then
\begin{equation}\label{eq:annular-decay}
 \lim_{j\to\infty}M_j=0 .
\end{equation}
\end{proposition}

\subsection{The equations and stability on the cylinder}

Since rescaling by $2^k$
replaces $M_j$ by $M_{j+k}$, we may therefore assume $(u,v)$ is stable in a neighborhood of $\{r\ge1\}$.

For $x=r\omega\in\R^N\setminus\{0\}$, let
\[
 s=\log r,\quad D=\partial_s=r\partial_r,\quad U=r^\alpha u~~\mbox{and}~~ V=r^\beta v,
 \quad E=U^{q+1}+V^{p+1}.
\]
And in $\Cyl=\R\times\Sph$, let $\int_I$ be the integral of $f$ over
$I\times\Sph$ with $\dd s\dd\omega=r^{-N}\dd x$. Using Emden--Fowler formula \cite[Section~2.1]{r4}, we have
\begin{equation}\label{eq:polar}
 -\Delta(r^{-c-\gamma}\zeta)=r^{-c-\gamma-2}L_\gamma\zeta
\end{equation}
and
\begin{equation}\label{eq:cyl}
 L_{\alpha-c}U=V^p,\qquad L_{\beta-c}V=U^q,
\end{equation}
where
\[ 
L_\gamma=-D^2-\Delta_\omega+2\gamma D+c^2-\gamma^2 .
\]
If $w=r^{-c-\delta}\zeta$, then by \eqref{eq:w-exponents} and \eqref{eq:polar} we deduce
\[
 \begin{aligned}
 r^bu^{q-1}w^2
 &=r^{-2+2\delta}U^{q-1}r^{-2c-2\delta}\zeta^2
 =r^{-N}U^{q-1}\zeta^2,\\
 r^{-a}v^{1-p}|\Delta w|^2
 &=r^{2+2\delta}V^{1-p}r^{-2c-2\delta-4}|L_\delta\zeta|^2
 =r^{-N}V^{1-p}|L_\delta\zeta|^2 .
 \end{aligned}
\]
Hence for any bounded interval $I\subset(0,\infty)$, by \eqref{eq:dirichlet-stability} we have
\begin{equation}\label{eq:cylstab}
 q\int_I U^{q-1}\zeta^2\le\frac1p\int_I V^{1-p}|L_\delta\zeta|^2,
 \quad \forall~\zeta\in H^2(I\times\Sph)\cap H^1_0(I\times\Sph),
\end{equation}
where $L_\delta=-D^2-\Delta_\omega+2\delta D+H$.

Noting 
\[
M_j=\int_{[j\log2,(j+1)\log2]}E,
\]
by Lemma~\ref{lem:ext-annuli} we deduce
\begin{equation}\label{eq:strip}
 \sup_{t\in\R}\int_{[t,t+1]}E\le 3\sup_{j\in\mathbb Z} M_j<\infty .
\end{equation}
In the rest of this section, we will make full use of \eqref{eq:cylstab} to prove
\begin{equation}\label{eq:local-energy}
 \sup_{R>5}\int_{[4,R]} E<\infty ,
\end{equation}
which combines $\sum_{j\ge6}M_j=\int_{[6\log 2,\infty)}E$ and $6\log2>4$ implies \eqref{eq:annular-decay}.

\subsection{A scalar inequality}\label{sec:cancel}

The matrix
\[
 M=\begin{pmatrix}
 q\lambda & -H\\
 -H & p\mu
 \end{pmatrix}
\]
is positive definite since $\det M=\Gamma-H^2>0$. For $\tau\in\R$, define
\[
 Q(z)=q\lambda-2Hz+p\mu z^2,\qquad
 \ell(z)=2\delta+\tau(1-z),\quad  \forall~z\in[0,\infty).
\]

\begin{lemma}\label{lem:coercivity}
Assume $a,b>-2$, $\alpha+\beta<2c$ and $\Gamma>H^2$.
After interchanging the equations if necessary, there exist
$\tau,~C_*\in\R$, $\varepsilon>0$ and a choice of sign such that
\begin{equation}\label{eq:coercivity}
 [\ell(z)-\Psi(z)]^2+\varepsilon(1+z^2)\le Q(z),
 \qquad\forall~z\ge0,
\end{equation}
where $\Psi(z)=C_*\big(1-\frac{z}{q}\big)_\pm^q$ and $t_\pm=\max\{\pm t,0\}$.
The negative part in $\Psi$ is used only if $q<1$. In particular,
$\Psi(z)=o(z)$ as $z\to\infty$ and $\tau^2+\varepsilon\le p\mu$.
\end{lemma}

\begin{proof}
If $Q(1)>4\delta^2$, then let
\[
 \Psi=0\qquad\text{and}\qquad \tau=\frac{2\delta(H-p\mu)}{Q(1)}.
\]
By Cauchy--Schwarz inequality for the inner product
defined by $M$, we have
\[
 \ell(z)^2
 =\frac{4\delta^2}{Q(1)^2}
   \big[(1,1)M(1,z)^{\mathsf T}\big]^2
 \le\frac{4\delta^2}{Q(1)}Q(z).
\]
Thus
\[
 Q-\ell^2\ge
 \left(1-\frac{4\delta^2}{Q(1)}\right)\lambda_{\min}(M)(1+z^2).
\]

If $Q(1)\le4\delta^2$, we will present the proofs in Appendix. By the choice of $\Psi$, we deduce
\[
\Psi(z)=o(z)\]
in both cases. hence \eqref{eq:coercivity} implies that
\[
 \tau^2+\varepsilon
 =\lim_{z\to\infty}\frac{(\ell-\Psi)^2+\varepsilon(1+z^2)}{z^2}
 \le p\mu .\qedhere
\]
\end{proof}

\subsection{The energy bound on the cylinder}\label{sec:local-proof}

We assume that all all bounds $C$ below are uniform in $R$ unless otherwise specified. For $R>5$, let
\[
 I=(3,R+1),\qquad J=(3,4)\cup(R,R+1),
\]
\[
\chi(s)=\eta(s-3)\eta(R+1-s),\qquad
 \eta(t)=\frac{\eta_0(t)}{\eta_0(t)+\eta_0(1-t)},
\]
where $\eta_0(t)=e^{-1/t}$ for $t>0$ and $\eta_0(t)=0$ for $t\le 0$. 
And define
\[
 F=\chi U^q,\qquad G=\chi V^p,\qquad
 E_U=\int_I\chi^2 U^{q+1},\qquad E_V=\int_I\chi^2 V^{p+1}.
\]
Then $\chi=1$ on $[4,R]$, $\chi^m$ is smooth for every $m>0$, and \eqref{eq:strip} and differentiation yield
\begin{equation}\label{eq:flat-cutoff}
 \int_J E\le 6\sup_j M_j,\quad |\chi'|\le C_\theta\chi^\theta\mathbf1_J\quad(\forall s\in I)
\end{equation}
for any $\theta\in [0,1)$.

\begin{proof}[\normalfont\bfseries Proof of Proposition~\ref{prop:decay}] Let $\varepsilon$, $\tau$, $\ell$, $Q$ and $\Psi$ be given in Lemma \ref{lem:coercivity}. We divide the proofs in five steps.

\emph{Step~1.} As in \cite[(6.3)--(6.4)]{r18},  multiplying the equations in \eqref{eq:cyl} by $\chi F$ and $\chi G$ respectively and integrating over $I\times\Sph$ we obtain
\[
 \int_I\chi F L_{\alpha-c}U
 =\int_I\chi^2 U^q V^p
 =\int_I\chi G L_{\beta-c}V=\int_I FG .
\]

In order use the stability condition, we define
\[
 \nu=\tau+2\delta,~~ \Omega_{ij}=x_i\partial_j-x_j\partial_i~~\mbox{and}~~
 \mathcal D_t f=\big((D+t)f,(\Omega_{ij}f)_{i<j}\big),
\]
where $t\in \R$. By \cite[Section~8, arXiv version]{DaiXu}, we have
\[
 \Omega_{ij}^*=-\Omega_{ij},\quad [\Omega_{ij},\Delta_\omega]=0,\quad
 \sum_{i<j}\Omega_{ij}^2=\Delta_\omega,\quad
 \sum_{i<j}|\Omega_{ij}f|^2=|\gradw f|^2 .
\]

Noting
\[
\int_I\chi^2f^kDf=-\frac2{k+1}\int_I\chi\chi' f^{k+1}
\]
and
\[
f^{1-k}|\mathcal D_t(\chi f^k)|^2
=k\nabla_{\Cyl}(\chi^2f^k)\cdot\nabla_{\Cyl}f
  +2kt\chi^2f^kDf+(\chi'+t\chi)^2f^{k+1}
\]for $k>0$ and $f>0$ being smooth on the closed strip $I\times\Sph$, we deduce that
\[
 \begin{aligned}
 \int_I f^{1-k}|\mathcal D_t(\chi f^k)|^2
 &=k\int_I\chi^2 f^kL_\gamma f
   +[t^2-k(c^2-\gamma^2)]\int_I\chi^2f^{k+1}\\
 &\quad+\int_I\left[(\chi')^2+
   \left(2t-\frac{4k(t-\gamma)}{k+1}\right)\chi\chi'\right]f^{k+1}.
 \end{aligned}
\]
Let $(f,k,\gamma,t)=(U,q,\alpha-c,\nu)$ and $(V,p,\beta-c,\tau)$, respectively. Noting $\chi^2 f^kL_\gamma f=FG$ in both cases, by \eqref{eq:flat-cutoff} we have
\begin{align}
 \int_I U^{1-q}|\mathcal D_\nu F|^2
 &=q\int_I FG-(q\lambda-\nu^2)E_U+O(1),\label{eq:testF}\\
 \int_I V^{1-p}|\mathcal D_\tau G|^2
 &=p\int_I FG-(p\mu-\tau^2)E_V+O(1).\label{eq:testG}
\end{align}

\emph{Step~2.} In order to apply \eqref{eq:testG} to \eqref{eq:cylstab}, we solve 
\[
L_\delta P=G~~\mbox{in}~\Cyl \]
and differentiate $P$ before imposing boundary conditions.
Let $g_\chi(0)=0$ and 
\[
 g_\chi(y)=|y|^{-c-\delta-2}G(\log|y|,y/|y|)~(~y\in R^N\setminus\{0\}),~~
 P(s,\omega)=e^{(c+\delta)s}(K*g_\chi)(e^s\omega).
\]
Then
\[
 0\le g_\chi\in C_c^\infty(\R^N),\quad g_\chi\not\equiv0,
\]
which combines elliptic regularity and \eqref{eq:polar} implies that
\[
P>0,\quad L_\delta P=G .
\]

In  the set $\operatorname{supp}g_\chi$, we have $e^3\le |y|\le e^{R+1}$ and
\[
 |e^s\omega-y|\asymp
 \begin{cases}
 |y|,&0\le s\le1,\\
 e^s,&s>R+2 .
 \end{cases}
\]
Hence for $0\le s\le1$, using $|\nabla^jK(x)|\le C|x|^{2-N-j}$ and $y=e^t\xi$ and by \eqref{eq:strip} we deduce
\begin{equation}\label{eq:s-0-1}
    \begin{aligned}
 \sum_{j=0}^2|\nabla_{\Cyl}^jP(s,\omega)|
 &\le C\int_{\R^N}|y|^{2-N}g_\chi(y)\dd y
 =C\int_I e^{-(c+\delta)t}G(t,\xi)\dd t\dd\xi\\
 &\le C\sum_{k\ge3}e^{-(c+\delta)k}\int_{[k,k+1]}G\le C .
 \end{aligned}
\end{equation}
Here we use $\int_{[k,k+1]}G\le C(\int_{[k,k+1]}V^{p+1})^{p/(p+1)}\le C$ by \eqref{eq:strip}.

For fixed $R$ and $s>R+2$, the above kernel bound implies
\begin{equation}\label{eq:s-R+2}
 |P|+|\nabla_{\Cyl}P|\le Ce^{-(c-\delta)s}\int_{\R^N}g_\chi\dd y
 \xrightarrow[s\to\infty]{}0.
\end{equation}
Let $\kappa=\varepsilon/2$, $m=p\mu-\tau^2-\kappa$, and $\zeta$ be smooth which is equal to zero in $(-\infty,1/2]$ and to one in $[1,\infty)$. Then by Lemma~\ref{lem:coercivity}, we know
\[
m\ge\kappa>0
\]
and by direct calculations, we have
\[
 L_\delta Z=\mathcal F,~~~~L_\delta(\zeta Z)=\mathcal F+\mathcal R,
\]
where
\[
  Z=(\mathcal D_\tau P,\sqrt m\,P),~~
 \mathcal F=(\mathcal D_\tau G,\sqrt m\,G),~~\mathcal R=(2\delta\zeta'-\zeta'')Z-2\zeta'DZ
\]
and
\[
 \operatorname{supp}\mathcal F\subset[3,R+1]\times\Sph,\qquad
 \operatorname{supp}\mathcal R\subset[0,1]\times\Sph.
\]
By \eqref{eq:s-0-1} and the positivity of $V$ in $[0,1]\times\Sph$, we have
\begin{equation}\label{eq:v-0-1}
    \int_{[0,1]} V^{1-p}|\mathcal R|^2
 \le C\int_{[0,1]}(|Z|^2+|DZ|^2)\le C .
\end{equation}

Fix $T>R+2$ and let $Z_T$ solve
\[
 \begin{cases}
 L_\delta Z_T=\mathcal F+\mathcal R &\text{in }(0,T)\times\Sph,\\
 ~~~Z_T=0 &\text{on }\{0,T\}\times\Sph .
 \end{cases}
\]
Since $e^{-\delta s}L_\delta e^{\delta s}=-D^2-\Delta_\omega+c^2$,
we deduce
\[
Z_T\in H^2\cap H^1_0.
\]
By the facts that $L_\delta(Z_T-\zeta Z)=0$, $H>0$, maximum principle and \eqref{eq:s-R+2}, we have
\begin{equation}\label{eq:Z-infty}
    \|Z_T-\zeta Z\|_\infty
 \le C\sup_\omega |Z(T,\omega)|\xrightarrow[T\to\infty]{}0 .
\end{equation}

Applying \eqref{eq:cylstab} to each component of $Z_T$ on $(0,T)$,
by the fact that $\mathcal F$ and $\mathcal R$ have disjoint supports we conclude that
\[
 \begin{aligned}
 q\int_I U^{q-1}|Z_T|^2
 &\le q\int_{(0,T)} U^{q-1}|Z_T|^2\\
 &\le\frac1p\int_{(0,T)} V^{1-p}|\mathcal F+\mathcal R|^2\\
 &=\frac1p\int_I V^{1-p}|\mathcal F|^2
    +\frac1p\int_{[0,1]}V^{1-p}|\mathcal R|^2 .
 \end{aligned}
\]
Hence letting $T\to\infty$ for fixed $R$, by \eqref{eq:testG}, \eqref{eq:v-0-1}, \eqref{eq:Z-infty}, the fact that $U^{q-1}$ is bounded on $\overline I\times\Sph$ and $\int_I V^{1-p}G^2=E_V$ we have
\begin{equation}\label{eq:stabDP}
 \begin{aligned}
 q\int_I U^{q-1}|Z|^2
 &\le\frac1p\int_I V^{1-p}(|\mathcal D_\tau G|^2+mG^2)+C\\
 &\le\int_I FG-\frac{\kappa}{p}E_V+C .
 \end{aligned}
\end{equation}

\emph{Step~3.} Since $\nu-\tau=2\delta$, $F$ vanishes at both ends of $I$, $L_\delta P=G$ and
\[
 \mathcal D_\nu^*\mathcal D_\tau
 =(-D+\nu)(D+\tau)-\Delta_\omega=L_\delta-H+\nu\tau,
\]
we deduce that
\[
 \int_I\mathcal D_\nu F\cdot\mathcal D_\tau P
 =\int_I FG-(H-\nu\tau)\int_I FP .
\]
Hence for $t\in\R$, by \eqref{eq:testF} and \eqref{eq:stabDP} we obtain
\begin{equation}\label{eq:cancel}
    \begin{aligned}
&~~~~~ \int_I U^{q-1}\bigl(|U^{1-q}\mathcal D_\nu F-t\mathcal D_\tau P|^2+t^2mP^2\bigr)\\
 &\quad=\int_I U^{1-q}|\mathcal D_\nu F|^2
   -2t\int_I\mathcal D_\nu F\cdot\mathcal D_\tau P
   +t^2\int_I U^{q-1}|Z|^2\\
 &\quad\le \underbrace{\left(q-2t+\frac{t^2}{q}\right)}_{=(t-q)^2/q}\int_I FG
    -(q\lambda-\nu^2)E_U
    +2t(H-\nu\tau)\int_I FP-\frac{t^2\kappa}{pq}E_V+C_t .
\end{aligned}
\end{equation}
Noting $\chi>0$ in $I$, we define
\[
 X=\chi U,~~ z=\frac{qP}{X}~~\mbox{and}~~
 Y=U^{1-q}\mathcal D_\nu F-q\mathcal D_\tau P.
\]
Thus by \eqref{eq:cancel} with $t=q$, we have
\begin{equation}\label{eq:balance}
 \int_I U^{q-1}\big\{|Y|^2+X^2[Q(z)-\ell(z)^2-\kappa z^2]\big\}
 +\frac{q\kappa}{p} E_V\le C .
\end{equation}

\emph{Step~4.} To apply \eqref{eq:coercivity} in \eqref{eq:balance}, we need to replace $\ell^2$ by $(\ell-\Psi)^2$. Let $w=X-P$, $Y=(Y_0,Y_\omega)$ and $ W=U^{q-1}X\Psi$. Then $ W=C_*\chi^{1-q}w_\pm^q$,
\[
\begin{aligned}
 Y_0&=U^{1-q}(D+\nu)F-q(D+\tau)P\\
    &=\chi'U+q\chi DU+\nu X-qDP-q\tau P\\
    &=X\ell+qDw+(1-q)\chi'U
\end{aligned}
\]
and
\begin{equation}\label{eq:completion}
\begin{aligned}
 |Y|^2-X^2\ell^2
 &=|Y_\omega|^2+(Y_0-X\Psi)^2-X^2(\ell-\Psi)^2\\
 &\quad+2X\Psi\big[qDw+(1-q)\chi'U\big],
\end{aligned}
\end{equation}
where $\ell=\ell(z)$ and $\Psi=\Psi(z)$. Noting
\[
 D(wW)=(q+1)W Dw+(1-q)\frac{\chi'}{\chi}wW
\]
and 
\[
(q+1)X-qw=X+qP=X(1+z),
\]
we obtain
\begin{equation}\label{eq:primitive}
\begin{aligned}
 &2W\big[qDw+(1-q)\chi'U\big]\\
 &\quad=\frac{2q}{q+1}D(wW)
  +\frac{2(1-q)}{q+1}\frac{\chi'}\chi W\big[(q+1)X-qw\big]\\
 &\quad=\frac{2q}{q+1}D(wW)
  +\frac{2(1-q)}{q+1}\chi\chi' U^{q+1}(1+z)\Psi .
\end{aligned}
\end{equation}
If $q\ge 1$,  by the fact that $w=-P<0$ at both endpoints we conclude $w_+=0$ nearby. If $q<1$, then $\chi^{1-q}$ vanishes smoothly at both endpoints. Hence $wW$ can extend by zero as a $C^1$ function satisfying
\begin{equation}\label{eq:ww-zero}
     \int_I D(wW)=\int_{\Sph}[wW]_{s=3}^{s=R+1}\dd\omega=0 .
\end{equation}

By~Lemma~\ref{lem:coercivity}, we have
\[
 Q-(\ell-\Psi)^2-\kappa z^2\ge\kappa(2+z^2)
 \ge\tfrac{\kappa}{2}(1+z)^2 .
\]
Thus by \eqref{eq:balance}, \eqref{eq:completion}, \eqref{eq:primitive}, \eqref{eq:ww-zero} and the fact that $U^{q-1}X^2=\chi^2U^{q+1}$, we deduce
\begin{equation}\label{eq:main-estimate}
    \min\{\kappa/2,q\kappa/p\}\mathcal J_R
 \le C+C\int_J|\chi\chi'|(1+z)|\Psi(z)|U^{q+1},
\end{equation}
where
\[
 \Theta=\chi(1+z)=\chi+qP/U,\qquad
 \mathcal J_R=\int_I\big(\Theta^2 U^{q+1}+\chi^2 V^{p+1}\big).
\]

\emph{Stem~5.} Let $\theta=0$ if $p\ge 1$ and $\theta=q<1$ if $p<1$.Then by Lemma \ref{lem:coercivity} and \eqref{eq:flat-cutoff}, we have
\[
|\Psi(z)|\le C(1+z)^\theta
\]
and
\[
 |\chi\chi'|(1+z)|\Psi(z)|
 \le C\chi^{1+\theta}(1+z)^{1+\theta}=C\Theta^{1+\theta}.
\]
Hence by \eqref{eq:flat-cutoff}, \eqref{eq:main-estimate} and H\"older's inequality, we obtain
\[
 \begin{aligned}
 \mathcal J_R
 &\le C+C\left(\int_J\Theta^2U^{q+1}\right)^{(1+\theta)/2}
          \left(\int_J U^{q+1}\right)^{(1-\theta)/2}\\
 &\le C+C\mathcal J_R^{(1+\theta)/2}
 \end{aligned}
\]
and $\mathcal J_R$ is uniformly bounded in $R$. Noting $\Theta\ge\chi=1$ in n $[4,R]$, we conclude that
\[
 \int_{[4,R]} E\le\mathcal J_R\le C,~~~\sum_{j\ge6}M_j<\infty
\]
and prove this proposition.
\end{proof}

\subsection{The necessary conditions in Theorem \ref{thm:weighted-complete} and Theorem \ref{thm:exterior}}

By $(i)$ of Remark \ref{rmk:tansform}, we only need to show the necessary conditions in Theorem \ref{thm:exterior}, which can be proved by the Liouville-type results given in \cite{r33}, Proposition \ref{prop:nonvanishing} and Proposition \ref{prop:decay}.

\section{Existence of positive stable radial solutions}\label{sec:w-existence}

Assume $a,b>-2$, $p,q>0$, $pq>1$ and $\alpha+\beta\le N-2$.
By \cite[Theorem~1.4(i)]{r2}, system~\eqref{eq:w-system} admits a positive
radial solution $(u,v)$ which is continuous at the origin (see also~\cite{r34}). We will prove such kind of solution $(u,v)$ is stable.

\subsection{The scaling derivatives}\label{sec:radial-scaling}

By \cite{r27}, we have
\[
\lim\limits_{r\to0^+}r^{N-1}u'(r)=\lim\limits_{r\to0^+}r^{N-1}v'(r)=0
\]
and
\begin{equation}\label{eq:flux}
 \left\{
       \begin{aligned}
         &-r^{N-1}u'=\int_0^r t^{N-1+a}v^p\dd t,\\
         &-r^{N-1}v'=\int_0^r t^{N-1+b}u^q\dd t
       \end{aligned}
     \right.
\end{equation}
for $t>0$. Then by direct calculations, \eqref{eq:flux} and the fact that $a,b>-2$, we deduce
\[
\lim\limits_{r\to0^+}ru'(r)=\lim\limits_{r\to0^+}rv'(r)=0
\]
and
\begin{equation}\label{eq:radial-linearized}
\left\{
       \begin{aligned}
         &-\Delta\Phi_u&=p r^a v^{p-1}\Phi_v,\\
         &-\Delta\Phi_v&=q r^b u^{q-1}\Phi_u,
       \end{aligned}
     \right.
\end{equation}
where
\[
\Phi_u=\alpha u+ru',~~\Phi_v=\beta v+rv'
\]
with $\Phi_u(0)=\alpha u(0)>0$ and $\Phi_v(0)=\beta v(0)>0$.

\subsection{Existence of globally stable solutions}

Suppose $\alpha+\beta<N-2$ and $\Gamma\le H^2$. Our aim is to show 
\[
\Phi_u>0,~~\Phi_v>0~~\mbox{in}~\R^N.
\]
We will follow the arguments in \cite[Lemma~2.5 and Theorem~1.1]{r14} for $a,b\ge0$ and $p,q\ge1$ (see also \cite{r5} for $a=b=0$).

Note that system \eqref{eq:w-system} has a singular solution
\begin{equation}\label{eq:singular-pair}
         (u_{\rm s},v_{\rm s})=\big(A_0r^{-\alpha}, B_0r^{-\beta}\big),
\end{equation}
where $A_0, B_0>0$ solves
\[
\left\{
       \begin{aligned}
         &B_0^p=\lambda A_0,\\
         &A_0^q=\mu B_0.
       \end{aligned}
     \right.
\]
Let $X=u/u_{\rm s}$ and $Y=v/v_{\rm s}$. By \eqref{eq:polar}, we have
\begin{equation}\label{eq:ratio-cyl}
 L_{\alpha-c}X=\lambda Y^p~~\mbox{and}~~ L_{\beta-c}Y=\mu X^q .
\end{equation}

Since $pq>1$, we may assume $p>1$. To allow $q<1$, we define 
\[
w=X^{1/p}.
\]
Then $X^q=w^{pq}$ is strictly convex in $w$ (cf.~\cite[(3.3)]{r7}).
By \eqref{eq:ratio-cyl}, Young's inequality and the fact that $e^{hs}L_\gamma e^{-hs}=L_{\gamma+h}$, we deduce
\[
 \begin{aligned}
 p w^{p-1}L_{\alpha-c}w
 &=\lambda\big(Y^p+(p-1)w^p\big)+p(p-1)w^{p-2}|Dw|^2\ge p w^{p-1}\lambda Y,\\
 L_{\beta-c}Y&=\mu w^{pq}\ge\mu\big(1+pq(w-1)\big)
 \end{aligned}
\]
and
\begin{equation}\label{eq:ratio-system}
\left\{
       \begin{aligned}
         &L_\delta A\le\lambda B,\\
         &L_{-\delta}B=\mu e^{hs}(1-w^{pq})\le pq\mu A,
       \end{aligned}
     \right.
\end{equation}
where
\[
 h=c-\tfrac12(\alpha+\beta)>0,\qquad
 A=e^{hs}(1-w),\qquad B=e^{hs}(1-Y).
\]

\emph{Claim:} $X<1$ and $Y<1$ in $\R^N$. Otherwise, suppose one of them reaches $1$. Noting that $X,Y\to0$ as $s\to-\infty$, we may assume $u$ meets $u_{\rm s}$ first at $r_0$. Then 
\[
(u-u_{\rm s})'(r_0)\ge0
\]
and
\[
 \big[r^{N-1}(u-u_{\rm s})'\big]'
 =r^{N-1+a}(v_{\rm s}^p-v^p)>0
\]
whenever $v<v_{\rm s}$. Thus $u-u_{\rm s}$ is strictly increasing after $t_0$ until $v$ meets $v_{\rm s}$. Since $u-u_{\rm s}\to0$ as $r\to\infty$ by \cite[Proposition~5.1, (5.5)]{r2}, there must be $s_0\ge \ln r_0$ such that
\[
u(e^{s_0})\ge u_s(e^{s_0}),~~~v(e^{s_0})\ge v_s(e^{s_0})
\]
and
\[
A(s_0)\le0,~~~B(s_0)\le0.
\]
Since both $A$ and $B$ are positive near $-\infty$ and tend to zero as $s\to-\infty$, $A$ and $B$ must both obtain their positive maximum values $\max A$ and $\max B$ in $(-\infty,s_0)$. By the second equation of \eqref{eq:ratio-system}, we know
\[
0<HB\le\mu e^{hs}(1-w^{pq})
\]
at this maximum point of $B$, which implies
\[
w<1~~\mbox{and}~~\mu e^{hs}(1-w^{pq})< pq\mu A.
\]
Hence by \eqref{eq:ratio-system} again, we have
\begin{equation}\label{eq:maximum-compare}
    H\max A\le\lambda\max B,\qquad H\max B< pq\mu\max A
\end{equation}
and
\[
H^2<\Gamma,
\]
which is a contradiction.

Similar to \cite{r14}, we define $b_\gamma=N-2-2\gamma$. By \eqref{eq:ratio-cyl}, we deduce
\begin{equation}\label{eq:X-Y-system}
    \left\{
       \begin{aligned}
         &D(e^{b_\alpha s}DX)=\lambda e^{b_\alpha s}(X-Y^p),\\
         &D(e^{b_\beta s}DY)=\mu e^{b_\beta s}(Y-X^q)
       \end{aligned}
     \right.
\end{equation}
with $DX=\Phi_u/u_{\rm s}$ and $DY=\Phi_v/v_{\rm s}$ both being positive for $s\ll0$. Suppose one of them first vanishes at $s_1$. Then by the facts that $D^2X(s_1)\le0$, $0<X,Y<1$ and \eqref{eq:X-Y-system}, we have
\begin{equation}\label{eq:X-Y-estimate}
    X\le Y^p,\qquad d_0:=Y-X^q\ge Y-Y^{pq}>0
\end{equation}
at $s_1$.
If $DY(s_1)=0$, then by \eqref{eq:X-Y-system}
\[
0\ge D^2Y(s_1)=\mu d_0>0,
\]
which is a contradiction. Hence 
\[
DY(s_1)>0,~~D(Y-X^q)(s_1)>0~~\mbox{and}~~D(X-Y^p)(s_1)<0,
\]
$X-Y^p$ decreases and $Y-X^q$ increases for $s>s_1$ and $|s-s_1|$ being small. By \eqref{eq:X-Y-system} and \eqref{eq:X-Y-estimate}, $e^{b_\alpha s}DX$ decreases and $e^{b_\beta s}DY$ increases for all $s>s_1$, and
\[
 D(DY+b_\beta Y)=\mu(Y-X^q)\ge\mu d_0>0,\quad\lim\limits_{s\to\infty}\big( DY+b_\beta Y\big)=\infty,
\]
which contradicts with the fact that $Y$ and $DY$ are bounded. Therefore,
\[
DX>0,\quad DY>0~~\mbox{in}~\R\times\Sph
\]
and
\[
\Phi_u,\Phi_v>0~~\mbox{in}~\R^N.
\]
By \eqref{eq:radial-linearized}, $(u,v)$ is globally stable.

\subsection{Exterior stability on the critical hyperbola}\label{sec:critical-radial}

Let $\alpha+\beta=N-2$. Proposition~\ref{prop:growth} excludes global
stability. Since $pq>1$, we may assume $p\alpha>\beta$. Then
\[
 p(N-2)>(p+1)\beta=N+a,\qquad q(N-2)-2-b=(q+1)\beta .
\]
By \cite[(2.1) and the proof of Theorem~1.4(iii)]{r2}, as $r\to\infty$ we have
\[
\left\{
       \begin{aligned}
         &\frac{\Phi_u}{u}=\alpha+\frac{ru'}u\to\alpha-(N-2)=-\beta<0,\\
         &\frac{\Phi_v}{v}=\beta+\frac{rv'}v\to\beta-\min\{N-2,(q+1)\beta\} =-\min\{\alpha,q\beta\}<0,
       \end{aligned}
     \right.
\]
which implies $(-\Phi_u,-\Phi_v)$ is positive near $\infty$. Hence by \eqref{eq:radial-linearized}, $(u,v)$ is stable outside a compact set (for $a=b=0$, the above arguments can be found in \cite{r25,r29}).

\section*{Appendix: Proof of Lemma~\texorpdfstring{\ref*{lem:coercivity}}{4.2} for $Q(1)\le4\delta^2$}\label{sec:algebra}

By symmetry, we assume that $\delta>0$. And we may also assume that $c-\delta=1$ in the proof of this Lemma. Otherwise, we divide $c,\delta,\alpha,\beta,\tau,\Psi$ by $c-\delta$, and divide $Q$,
$(\ell-\Psi)^2$ and $\varepsilon$ by $(c-\delta)^2$.

Let $A=q\lambda$, $B=p\mu$, $T=c+\delta(>1)$ and $h=c-(\alpha+\beta)/2\in(0,1)$.
Then
\[
 \begin{gathered}
 2\delta=T-1,\quad H=T,\quad \alpha=T-h,\quad \beta=1-h,\\
 \lambda=(T-h)(1+h),\qquad \mu=(1-h)(T+h)
 \end{gathered}
\]
and
\[
Q(z)=A-2Tz+Bz^2,~~~~\ell(z)=T-1+\tau(1-z).
\]

Since $Q(1)\le(T-1)^2$ and $\Gamma>T^2$, we have
\[
 \begin{aligned}
 A+B\le T^2+1,~~(B-1)(T^2-B)\ge AB-T^2>0,~~B>(T-h)(T+h)
 \end{aligned}
\]
and
\[
T^2-h^2<B<T^2,~~~A<1+h^2.
\]
Choose $\xi>0$ such that
$\max\{T^2/A,T^2-h^2\}<\xi^2\le B$ and define
\[
 d=T^2-\xi^2,\qquad k=T+(T-1)\xi-\xi^2=(T-\xi)(1+\xi).
\]
Then 
\[
0<k/d=(1+\xi)/(T+\xi)<1~~~\mbox{and}~~d<h^2.
\]

\proofpart{Case 1. $\alpha\ge c$, or equivalently $T-1\ge2h$} We choose $\xi^2<B$ and rewrite $Q$ as
\begin{equation}\label{eq:two-gaps}
 Q(z)=\frac{(\xi^2z-T)^2}{\xi^2}+a_0+b_0z^2,
\end{equation}
where $a_0=A-T^2/\xi^2>0$ and $b_0=B-\xi^2\ge0$. Then
\[
 \lambda=T+h(T-1-h)\ge T+h^2\ge(1+h)^2>4h^2,\qquad
 q=\frac{A}{\lambda}<\frac{1+h^2}{\lambda}<1.
\]
Let
\[
 \rho=T(1-T/\lambda),\qquad t=\frac{\xi^2(z-q)}{\rho},\qquad
 \tau=-\xi,\qquad \Psi(z)=\frac{k}{\xi}t_+^q
\]
and
\[
R=\xi^2z-T,~~~W=t_+^q-1.
\]
By direct calculations, we deduce
\[
t_+=(\xi^2q/\rho)(1-z/q)_-,~~~2\rho\ge 2Th^2/(T+h^2)>h^2>k
\]
and 
\[
 R=\rho(t-1)+\frac{\xi^2a_0}{\lambda},\qquad
 \xi(\ell-\Psi)=R-kW .
\]
Hence by \eqref{eq:two-gaps}, the facts that $W(t-1)\ge W^2$, $W\ge-1$ and $k<h^2<\lambda/4$, we have
\[
 \begin{aligned}
 W(2R-kW)
 &=2\rho W(t-1)-kW^2+\frac{2\xi^2a_0}{\lambda}W\\
 &\ge(2\rho-k)W^2-\frac{2\xi^2a_0}{\lambda}
 \ge-\frac{2\xi^2a_0}{\lambda},\\
 Q-(\ell-\Psi)^2
 &=a_0+b_0z^2+\frac{k}{\xi^2}W(2R-kW)\\
 &\ge(1-2k/\lambda)a_0+b_0z^2\ge\tfrac12a_0+b_0z^2.
 \end{aligned}
\]
Thus $\varepsilon=\min\{a_0/2,b_0\}>0$ is the desired number.

\proofpart{Case 2. $\alpha<c$, or equivalently $T-1<2h$}
Let $\xi^2=B$. We keep $p,q,\alpha,\beta$ in their original order
and use tildes for the functions after interchanging the equations. Then $p>1$ and
\[
 \widetilde Q(z)=B-2Tz+Az^2
 =\frac{(\xi^2-Tz)^2}{\xi^2}+a_0z^2,\qquad
 \widetilde\ell(z)=1-T+\tau(1-z).
\]
Let
\begin{equation}\label{eq:y}
 \theta=1+\frac{T-1}{h},\quad
 y=1-\frac{\xi^2}{Tp}=1-\frac\mu T=\frac{\theta h^2}{T},
 \quad Tp(1-y)=T^2-d
\end{equation}
and
\[
 \begin{aligned}
 R=\xi^2-Tz,~~ W(R)=\left(1+\frac R{Tpy}\right)_+^p-1,~~
 \tau=-T/\xi,~~ \widetilde\Psi(z)&=-\frac{k}{\xi}\frac{(1-z/p)_+^p}{y^p}.
 \end{aligned}
\]
Direct calculations implies that
\[
1<T<\theta<3,~~~~0<y<1
\]
\[
 1+\frac R{Tpy}=\frac{1-z/p}{y}
 ~~\mbox{and}~~
 -\xi(\widetilde\ell-\widetilde\Psi)=R-kW(R).
\]
Since $W$ is convex, $W(0)=0$,  $RW(R)>0$ for $R\ne0$, $R\le\xi^2$ and
$W(\xi^2)=y^{-p}-1$, we conclude that the quotient $W(R)/R$ is
non-decreasing and
\begin{equation}\label{eq:sec}
 0<\frac{kW(R)}R\le\frac{k}{\xi^2}(y^{-p}-1)
 <\frac d{\xi^2}(y^{-p}-1),~~\forall ~R\ne0.
\end{equation}

Hence we only need to prove
\begin{equation}\label{eq:scalar-bound}
 d\,y^{-p}<2T^2-d.
\end{equation}
In fact, for $R\ne0$, by \eqref{eq:sec} and \eqref{eq:scalar-bound} we have
\[
 0<\frac{kW(R)}R<\frac{d(y^{-p}-1)}{\xi^2}
 <\frac{2(T^2-d)}{\xi^2}=2~~\mbox{and}~~ |R-kW(R)|<|R| .
\]
Consequently, for $z\ge0$ we deduce 
\[
 F(z):=\widetilde Q-(\widetilde\ell-\widetilde\Psi)^2
 =a_0z^2+\frac{R^2-(R-kW(R))^2}{\xi^2}\ge a_0z^2 .
\]
Noting that $R=\xi^2>0$ at $z=0$ and $F(0)>0$, we have
\[
 \inf_{z\ge0}\frac{F(z)}{1+z^2}
 \ge \varepsilon:=\tfrac12\min\big\{\min_{[0,1]}F,a_0\big\}>0 .
\]

To prove \eqref{eq:scalar-bound}, we first use $d<h^2<Ty\le T\sqrt y$ to get
\[
 \log\frac d{h^2}\le\frac{d-h^2}{h^2}
 \le\frac{d-h^2}{T\sqrt y}.
\]
Since
\[
\frac{\dd}{\dd v}\left(\frac{v-1}{\sqrt v}-\log v\right)
 =\frac{(\sqrt v-1)^2}{2v^{3/2}}\ge0
 \]
 for $v\ge1$, we deduce 
\[
\log v\le\frac{v-1}{\sqrt v}
\]
for $v\ge1$. Hence applying the above inequality to $v=\theta/T$ and $v=1/y$ respectively, by \eqref{eq:y} and the fact that $(T+1)/\sqrt T\le(\theta+1)/\sqrt\theta$ we obtain
\[
 \begin{aligned}
 \log\frac{\theta^2d\,y^{-p}}{T^2}
 &=\log\frac{\theta}{T}+\log\frac d{h^2}+(p-1)\log\frac1y\\
 &\le\frac{\theta-T}{\sqrt{\theta T}}+
 \frac{d-h^2+T(p-1)(1-y)}{T\sqrt y}\\
 &=\frac{\theta-T}{\sqrt{\theta T}}+
 \frac{(T-1)(T+h)}{T\sqrt y}\\
 &=\frac{(\theta-1)(T+1)}{\sqrt{\theta T}}
 \le\theta-\theta^{-1}.
 \end{aligned}
\]

For $1\le v\le3$, we define 
\[
F_0(v)=\log(2v^2-1)-v+v^{-1}.
\]
Then
\[
 \begin{aligned}
 F_0''(v)=-\frac{4(2v^2+1)}{(2v^2-1)^2}+\frac{2}{v^3}<0~~\mbox{with}~~F_0(1)=0,~~ F_0(3)=\log17-\tfrac83>0 .
 \end{aligned}
\]
Hence
\[
F_0(\theta)\ge0.
\]
By the facts that $d<h^2$ and $\theta h=T-1+h<T$, we have
\[
 \log\frac{\theta^2 d\,y^{-p}}{T^2}
 \le\theta-\theta^{-1}\le\log(2\theta^2-1),~~~
 d\,y^{-p}\le2T^2-\frac{T^2}{\theta^2}<2T^2-d
\]
and prove \eqref{eq:scalar-bound}.\hfill\qedsymbol

\medskip
\noindent\textbf{Use of AI.}
We conceived and organized the mathematical arguments.
With the assistance of AI, we performed calculations
and prepared a preliminary draft.
We ourselves substantially condensed the draft
and refined the English throughout.


\begin{thebibliography}{99}
\setlength{\itemsep}{0pt}
\setlength{\parsep}{2.85pt plus 1pt minus 2.8pt}
\setlength{\parskip}{\parsep}
\interlinepenalty=10000
\bibitem{r1} A. Bahri and P.-L. Lions,
Solutions of superlinear elliptic equations and their Morse indices,
Comm. Pure Appl. Math. \textbf{45} (1992), 1205--1215.

\bibitem{r2} M.-F. Bidaut-V\'eron and H. Giacomini,
A new dynamical approach of Emden--Fowler equations and systems,
Adv. Differential Equations \textbf{15} (2010), 1033--1082.

\bibitem{r3} X. Cabr\'e and A. Capella,
On the stability of radial solutions of semilinear elliptic equations
in all of $\mathbb R^n$, C. R. Math. Acad. Sci. Paris
\textbf{338} (2004), 769--774.

\bibitem{r4} P. Caldiroli and R. Musina,
Rellich inequalities with weights,
Calc. Var. Partial Differential Equations
\textbf{45} (2012), 147--164.

\bibitem{r5} W. Chen, L. Dupaigne and M. Ghergu,
A new critical curve for the Lane--Emden system,
Discrete Contin. Dyn. Syst. \textbf{34} (2014), 2469--2479.

\bibitem{r6} Z. Cheng and G. Huang,
A Liouville theorem for the subcritical Lane--Emden system,
Discrete Contin. Dyn. Syst. \textbf{39} (2019), 1359--1377.

\bibitem{r7} Z. Cheng, L.-H. Huang and W. Zou,
Nonexistence of positive solutions stable outside a compact set
for the Lane--Emden system in a half-space,
preprint (2026), arXiv:2611.10421.

\bibitem{r8} S. Chen, Y. Liu, J. Wei and W. Yang,
Nonradial stable solutions near the Joseph--Lundgren threshold,
preprint (2026), arXiv:2608.10501.

\bibitem{r9} C. Cowan,
Liouville theorems for stable Lane--Emden systems and biharmonic problems,
Nonlinearity \textbf{26} (2013), 2357--2371.

\bibitem{r10} C. Cowan and N. Ghoussoub,
Regularity of semi-stable solutions to fourth order nonlinear
eigenvalue problems on general domains,
Calc. Var. Partial Differential Equations
\textbf{49} (2014), 291--305.

\bibitem{DaiXu} F. Dai and Y. Xu,
Spherical harmonics, Chapter~1 of \emph{Approximation Theory and
Harmonic Analysis on Spheres and Balls}, Springer, 2013,
\href{https://arxiv.org/pdf/1304.2585}{arXiv:1304.2585}.

\bibitem{r11} E. N. Dancer,
Stable and finite Morse index solutions on $\mathbb R^n$ or on
bounded domains with small diffusion,
Trans. Amer. Math. Soc. \textbf{357} (2005), no.~3, 1225--1243.

\bibitem{r12} E. N. Dancer, Y. Du and Z. Guo,
Finite Morse index solutions of an elliptic equation with
supercritical exponent,
J. Differential Equations \textbf{250} (2011), 3281--3310.

\bibitem{r13} J. D\'avila, L. Dupaigne, K. Wang and J. Wei,
A monotonicity formula and a Liouville-type theorem for a fourth order
supercritical problem, Adv. Math. \textbf{258} (2014),~240--285.

\bibitem{r14} D. Devine and P. Karageorgis,
Stability of positive radial steady states for the parabolic
H\'enon--Lane--Emden system,
Nonlinear Anal. \textbf{262} (2026), 113945.

\bibitem{r15} Y. Du and Z. Guo,
Finite Morse index solutions of weighted elliptic equations and
the critical exponents, Calc. Var. Partial Differential Equations
\textbf{54} (2015), 3161--3181.

\bibitem{r16} L. Dupaigne and A. Farina,
Stable solutions of $-\Delta u=f(u)$ in $\mathbb R^N$,
J. Eur. Math. Soc. \textbf{12} (2010), 855--882.

\bibitem{r17} L. Dupaigne, A. Farina and B. Sirakov,
Regularity of the extremal solutions for the Liouville system,
in \emph{Geometric Partial Differential Equations}, CRM Series 15,
Edizioni della Normale, Pisa, 2013, 139--144.

\bibitem{r18} L. Dupaigne, M. Ghergu and H. Hajlaoui,
Asymptotically homogeneous solutions of the supercritical
Lane--Emden system, Calc. Var. Partial Differential Equations
\textbf{64} (2025), article 128.

\bibitem{r19} A. Farina,
Liouville-type results for solutions of $-\Delta u=|u|^{p-1}u$
on unbounded domains of $\mathbb R^N$,
C. R. Math. Acad. Sci. Paris \textbf{341} (2005), 415--418.

\bibitem{r20} A. Farina,
On the classification of solutions of the Lane--Emden equation
on unbounded domains of $\mathbb R^N$,
J. Math. Pures Appl. (9) \textbf{87} (2007), 537--561.

\bibitem{r21} M. Fazly,
Liouville type theorems for stable solutions of certain elliptic systems,
Adv. Nonlinear Stud. \textbf{12} (2012), 1--17.

\bibitem{r22} M. Fazly and N. Ghoussoub,
On the H\'enon--Lane--Emden conjecture,
Discrete Contin. Dyn. Syst. \textbf{34} (2014), 2513--2533.

\bibitem{r23} H. Hajlaoui, A. Harrabi and F. Mtiri,
Liouville theorems for stable solutions of the weighted
Lane--Emden system, Discrete Contin. Dyn. Syst.
\textbf{37} (2017), 265--279.

\bibitem{r24} L.-H. Huang and W. Zou,
Liouville-type theorems for stable solutions of the H\'enon--Lane--Emden
system, J. Lond. Math. Soc. \textbf{113} (2026), e70412.

\bibitem{r25} J. Hulshof and R. C. A. M. van der Vorst,
Asymptotic behaviour of ground states,
Proc. Amer. Math. Soc. \textbf{124} (1996), 2423--2431.

\bibitem{r26} D. D. Joseph and T. S. Lundgren,
Quasilinear Dirichlet problems driven by positive sources,
Arch. Rational Mech. Anal. \textbf{49} (1973), 241--269.

\bibitem{KillipVisan} R. Killip and M. Vi\c{s}an,
The defocusing energy-supercritical nonlinear wave equation in three
space dimensions, Trans. Amer. Math. Soc.
\textbf{363} (2011), 3893--3934,
\href{https://arxiv.org/pdf/1001.1761v1\#page=22}{arXiv:1001.1761v1}.

\bibitem{r27} K. Li and Z. Zhang,
Proof of the H\'enon--Lane--Emden conjecture in $\mathbb R^3$,
J. Differential Equations \textbf{266} (2019), 202--226.

\bibitem{r28} S. Li and Z. Zhang,
\emph{Topological and Variational Methods and Applications}
(in Chinese), Science Press, Beijing, 2021.

\bibitem{r29} P.-L. Lions,
The concentration-compactness principle in the calculus of variations.
The limit case. I, Rev. Mat. Iberoam. \textbf{1} (1985), no.~1, 145--201.

\bibitem{r30} E. Mitidieri,
A Rellich type identity and applications,
Comm. Partial Differential Equations \textbf{18} (1993), 125--151.

\bibitem{r31} M. Montenegro,
Minimal solutions for a class of elliptic systems,
Bull. London Math. Soc. \textbf{37} (2005), 405--416.

\bibitem{r32} F. Mtiri and D. Ye,
Liouville theorems for stable at infinity solutions of Lane--Emden
system, Nonlinearity \textbf{32} (2019), 910--926.

\bibitem{r33} OpenAI,
\href{https://github.com/openai/math/tree/main/preprints/The-Subcritical-Henon-Lane-Emden-Conjecture-September-24-2026}{The subcritical H\'enon--Lane--Emden conjecture},
\newline preprint, September~24,~2026.

\bibitem{r34} Q. H. Phan,
Liouville-type theorems and bounds of solutions for Hardy--H\'enon
elliptic systems, Adv. Differential Equations \textbf{17}
(2012), 605--634.

\bibitem{r35} J. Serrin and H. Zou,
Existence of positive solutions of the Lane--Emden system,
Atti Sem. Mat. Fis. Univ. Modena \textbf{46}
(1998), suppl., 369--380.

\bibitem{r36} P. Souplet,
The proof of the Lane--Emden conjecture in four space dimensions,
Adv. Math. \textbf{221} (2009), 1409--1427.

\bibitem{r37} R. C. A. M. van der Vorst,
Variational identities and applications to differential systems,
Arch. Rational Mech. Anal. \textbf{116} (1992), 375--398.

\bibitem{r38} C. Wang and D. Ye,
Some Liouville theorems for H\'enon type elliptic equations,
J. Funct. Anal. \textbf{262} (2012), 1705--1727.
Corrigendum, ibid. \textbf{263} (2012), 1766--1768.
\end{thebibliography}
\end{document}